\documentclass[11pt,reqno]{article}

\usepackage{amsmath,amssymb,amsthm}
\usepackage[margin=3.2cm]{geometry}

\theoremstyle{plain}
\newtheorem{theorem}{Theorem}
\newtheorem{lemma}[theorem]{Lemma}

\newtheorem{remark}{Remark}

\newcommand{\R}{\mathbb{R}}

\begin{document}

\title{On the spectra of the mixed restricted-regional\\ fractional Laplacians in a half-cylinder}
\author{Egor Ignatev\footnote{St.Petersburg State University, 
Universitetskii pr. 28, St.Petersburg, 198504, Russia},~ 
\setcounter{footnote}{6}
Alexander I. Nazarov\footnote{
St.Petersburg Dept. of Steklov Institute, Fontanka 27, St.Petersburg, 191023, 
Russia. Supported by the Ministry of Science and Higher Education of the Russian 
Federation (agreement 075-15-2025-344 dated 29/04/2025 for Saint Petersburg 
Leonhard Euler International Mathematical Institute)}, \\Pavel Nichitenko$^*$ 
and Artur Tursunbaev$^*$
}
\date{}

\maketitle

\begin{abstract}
We study mixed (restricted-regional) Dirichlet and Neumann fractional Laplacians in half-cylindrical domains. Somewhat unexpectedly, the spectra of these operators contain a discrete component under the 
threshold of essential spectrum.
\end{abstract}

\section{Introduction and main results}

In recent decades, a lot of effort has been invested in studying nonlocal integro-differential operators, in particular, various fractional Laplacians $(-\Delta)^s$ (FLs, for brevity).

Let $\Omega\subset\mathbb R^d$ be a (Lipschitz, for simplicity) domain. The {\bf restricted} (Dirichlet) FL of order $s>0$ in $\Omega$ is the self-adjoint operator defined by its quadratic form
$$
Q_{s,\Omega}^{\rm R}[u]\equiv ((-\Delta_{\Omega})^s_{\rm R}u,
u):=\int\limits_{\mathbb R^d}|\xi|^{2s}|{\cal F}\!_du(\xi)|^2\, 
d\xi
$$
where ${\cal F}\!_d$ is the Fourier transform
$$
{\cal F}\!_d{u}(\xi)=\frac{1}{(2\pi)^{\frac d2}} \int\limits_{\mathbb R^d} e^{-i\langle\xi,x\rangle}u(x)~\!dx.
$$
The domain of $Q_{s,\Omega}^{\rm R}$ is the classical
Sobolev--Slobodetskii space (see \cite[Ch. 4]{Tr} or 
\cite{DNPV})
\begin{equation}
\label{dom}
{\rm Dom}(Q_{s,\Omega}^{\rm R})=\widetilde{H}
^s(\Omega):=\{u\in H^s(\mathbb R^d)\,:\,
{\rm supp}\, u\subset\overline{\Omega}\};
\end{equation}
we recall that $H^s(\mathbb R^d)=W^s_2(\mathbb R^d)$ is defined by the completion of ${\cal \mathcal C}^\infty_0(\mathbb{R}^d)$ with
respect to the norm
$$
\|u\|_s^2=\int\limits_{\mathbb R^d}\left(1+|\xi|^2\right)^s|\mathcal Fu(\xi)|^2~\!d\xi.
$$

In what follows, we assume $s\in(0,1)$. Then the following relation is well known:
$$
Q_{s,\Omega}^{\rm R}[u]=c_{d,s}
\iint\limits_{\mathbb R^d\times\mathbb R^d} 
\frac{|u(x)-u(y)|^2}{|x-y|^{d+2s}}\, dx\,dy, $$
where
$$
c_{d,s}=2^{2s-1}\pi^{-\frac d2}\,\frac{\Gamma(\frac{d+2s}{2})}{|\Gamma(-s)|}.
$$

Another type of FLs, the {\bf regional} ones, are defined for $s\in(0,1)$ by the quadratic form
\begin{equation}
\label{reg}
Q_{s,\Omega}^{\rm Reg}[u]=c_{d,s}
\iint\limits_{\Omega\times\Omega} 
\frac{|u(x)-u(y)|^2}{|x-y|^{d+2s}}\, dx\,dy. 
\end{equation}
The form \eqref{reg} can be considered on two natural domains: 
\begin{enumerate}
    \item for the domain $\widetilde H^s(\Omega)$
we arrive at the {\bf Dirichlet regional} FL 
$(-\Delta^D_{\Omega})^s_{\rm Reg}$; 
\item for the domain 
$$
H^s(\Omega)=\left\{u\big|_{\Omega}\,:\,u\in H^s(\mathbb R^d)\right\},
$$
we obtain the {\bf Neumann regional} FL 
$(-\Delta^N_{\Omega})^s_{\rm Reg}$.
\end{enumerate}

\begin{remark} 
We recall that
$$
\widetilde H^s(\Omega)=H^s(\Omega) \quad\mbox{if}\quad s\in(0, 1/2); \qquad 
\widetilde H^s(\Omega)\subsetneq H^s(\Omega)\quad\mbox{if}\quad 
s\geqslant1/2,
$$
see, e.g., \cite[4.3.2]{Tr}. Notice also that in the ``critical'' case $s=1/2$ the space $\widetilde H^{1/2}(\Omega)$ is not closed with respect to the norm generated by the form $Q_{1/2,\Omega}^{\rm Reg}$; its closure is just $H^{1/2}(\Omega)$. So, the Dirichlet and Neumann regional FLs coincide for $s\leqslant 1/2$ and differ for $s>1/2$. 

For some other types of fractional Laplacians, see, e.g., \cite{MN19} and references therein.
\end{remark}

In this paper, we deal with the {\bf mixed} (restricted-regional) FLs in half-cylindrical domains. Namely, let $\omega\subset\R^n$ be a bounded Lipschitz domain and let 
$$
\Omega=\omega\times\mathbb R; \qquad \Omega_+=\omega\times\mathbb R_+
$$
be, respectively, the cylinder and half-cylinder in $\mathbb R^{n+1}$ with the base $\omega$. The variables in $\mathbb R^{n+1}$ will be denoted as $X=(x;t)$ and $Y=(y;\tau)$.

We define the mixed quadratic form
\begin{equation}
\label{mix}
Q_{s,\Omega_+}^{\rm Mix}[u]=c_{n+1,s}
\iint\limits_{\mathbb R^{n+1}_+\times\mathbb R^{n+1}_+} 
\frac{|u(X)-u(Y)|^2}{|X-Y|^{n+1+2s}}\, dX\,dY. 
\end{equation}
It is easy to see that this form is restricted in $x$ and regional in $t$. As earlier, it can be considered on two natural domains: 
\begin{enumerate}
\item the operator generated by $Q_{s,\Omega_+}^{\rm Mix}$ with the domain $\widetilde H^s(\Omega_+)$
will be called the {\bf Dirichlet mixed} FL 
$(-\Delta^D_{\Omega_+})^s_{\rm Mix}$; 
\item the operator generated by $Q_{s,\Omega_+}^{\rm Mix}$ with the domain 
$$
\widehat H^s(\Omega_+)=\left\{u\in H^s(\mathbb R^{n+1}_+)\,:\,{\rm supp}\, u\subset\overline{\Omega_+}\right\},
$$
will be called the {\bf Neumann mixed} FL 
$(-\Delta^N_{\Omega_+})^s_{\rm Mix}$.
\end{enumerate}
Again, these operators coincide for $s\leqslant 1/2$.
\medskip

The spectra of {\bf restricted} FL in domains with  cylindrical outlets to infinity were studied in \cite{BN}. In particular, it was proved that the spectra of both operators $(-\Delta_{\Omega})^s_{\rm R}$ and $(-\Delta_{\Omega_+})^s_{\rm R}$ coincide with the ray 
\begin{equation}\label{ess}
\sigma((-\Delta_{\Omega})^s_{\rm R})=\sigma_{ess}((-\Delta_{\Omega})^s_{\rm R})=\sigma((-\Delta_{\Omega_+})^s_{\rm R})=\sigma_{ess}((-\Delta_{\Omega_+})^s_{\rm R})=[\Lambda_s(\omega), +\infty),
\end{equation}
where $\Lambda_s(\omega)>0$ is the principal (smallest) eigenvalue of the restricted FL on the cross-section $\omega$.\footnote{ We recall that the spectrum of $(-\Delta_{\omega})^s_{\rm R}$ is purely discrete, its principal eigenvalue 
$\Lambda_s(\omega)$ is simple and the corresponding eigenfunction $\Phi_s$ can be chosen positive in $\omega$.
}
\medskip

It turns out that, in contrast, the spectra of both mixed operators $(-\Delta^D_{\Omega_+})^s_{\rm Mix}$ and $(-\Delta^N_{\Omega_+})^s_{\rm Mix}$ contain points of the discrete spectrum below the threshold. Here we formulate the main results of the paper.

\begin{theorem}\label{thm:main1}
The essential spectra of both operators $(-\Delta^D_{\Omega_+})^s_{\rm Mix}$ and $(-\Delta^N_{\Omega_+})^s_{\rm Mix}$ coincide with the ray 
\begin{equation}\label{ess-mix}
\sigma_{ess}((-\Delta^D_{\Omega_+})^s_{\rm Mix})=\sigma_{ess}((-\Delta^N_{\Omega_+})^s_{\rm Mix})=[\Lambda_s(\omega), +\infty).
\end{equation}
\end{theorem}

\begin{theorem}\label{thm:main2}
The discrete spectra of $(-\Delta^D_{\Omega_+})^s_{\rm Mix}$ and $(-\Delta^N_{\Omega_+})^s_{\rm Mix}$ are not empty. Namely, for both operators, there is at least one eigenvalue in the interval $(0,\Lambda_s(\omega))$.
The principal eigenvalues (we denote them 
$\lambda_{1,s}^{MD}(\Omega_+)$ and $\lambda_{1,s}^{MN}(\Omega_+)$ respectively) are simple, and corresponding eigenfunctions can be chosen positive in $\Omega_+$.
\end{theorem}

\begin{theorem}\label{thm:main3}
Let $1/2<s<1$. Then
\begin{equation}\label{N<D}
\lambda_{1,s}^{MN}(\Omega_+)<\lambda_{1,s}^{MD}(\Omega_+).
\end{equation}
\end{theorem}

\begin{remark}
For $s\leqslant 1/2$ we trivially have $\lambda_{1,s}^{MN} (\Omega_+)= \lambda_{1,s}^{MD}(\Omega_+)$. 
\end{remark}

\begin{theorem}\label{thm:main4}
Let $n\ge2$. For any $N\in\mathbb N$ there is a domain 
$\omega\subset\mathbb R^n$ such that the spectra of both mixed FLs contain at least $N$ eigenvalues (counted with multiplicities).
\end{theorem}

\begin{remark}\label{rem:LLM}
 The original proof of Theorem \ref{thm:main2} was given by the LLM Claude (Anthropic), which was directed jointly by 
E.I., P.N., and A.T. 
\end{remark}

In what follows we denote by $B_r^d(x)$ the ball in $\mathbb R^d$ with radius $r$ centered in $x$. We use letter $C$ to denote various positive constants. To indicate that $C$ depends on some parameters, we list them in the parentheses: $C(\dots)$. We do not indicate the dependence of $C$ on $n$ and $s$.

\section{Proof of Theorem \ref{thm:main1}}

It is well known, see, e.g., \cite[Lemma 2.2]{MN19}, that for $u\in \widetilde H^s(\Omega_+)$ we have
\begin{equation}
\label{killing1}
Q_{s,\Omega_+}^{\rm R}[u]=Q_{s,\Omega_+}^{\rm Mix}[u]+\int\limits_{\mathbb R^{n+1}_+} 
|u(X)|^2M(X)\, dX,     
\end{equation}
where 
$$
M(X)=2c_{n+1,s} \int\limits_{\mathbb R^{n+1}_-} 
\frac{dY}{|X-Y|^{n+1+2s}} 
$$
is the so-called {\bf killing measure} of the half-space $\mathbb R^{n+1}_+$. We write the latter integral in cylindrical coordinates:
\begin{multline}
\label{killing}
M(x;t)=2c_{n+1,s} \, \frac{2\pi^{\frac n2}}{\Gamma(\frac n2)} \int\limits_{-\infty}^0 \int\limits_0^\infty 
\frac{r^{n-1}drd\tau}{(r^2+(t-\tau)^2)^{\frac{n+1+2s}2}}
= 2^{2s+1}\pi^{-\frac 12}\,\frac{\Gamma(\frac{n+1+2s}{2})}{|\Gamma(-s)| \Gamma(\frac n2)} \times \\
\times \int\limits_{-\infty}^0 \frac {d\tau}{(t-\tau)^{1+2s}} \int\limits_0^\infty 
\frac{\rho^{n-1}d\rho}{(\rho^2+1)^{\frac{n+1+2s}2}} 
= 2^{2s-1}\pi^{-\frac 12}\,\frac{\Gamma(\frac{1+2s}{2})}{\Gamma(1-s)}\, t^{-2s} =: K_s t^{-2s}.
\end{multline}
We follow the idea of \cite[Theorem 3]{BN}. The next statement is an analog of \cite[Theorem 2]{BN}.

\begin{lemma}
\label{lm:eps}
For any $R>0$ and for every
$u\in \widehat H^s(\Omega_+)$
one has
\begin{equation}
\label{eq:lower-bound}
Q_{s,\Omega_+}^{\rm Mix}[u]\geqslant\bigl(\Lambda_s(\omega)-CR^{-2s}\bigr)\|u\|_{L^2(\Omega_+)}^2
-C\|u\|_{L^2(\omega\times(0,2R))}^2,
\end{equation}
where $C$ does not depend on $u$ and $R$.
\end{lemma}

\begin{proof}
We choose smooth cutoff functions $\chi,\eta\colon [0,+\infty)\to[0,1]$ such that
\[
\chi^2+\eta^2=1,\qquad\chi=0 \quad\text{on } [0,1],\qquad
\chi=1 \quad\text{on } [2,+\infty) 
\]
and put
\[
\chi_R(t)=\chi(t/R),\qquad\eta_R(t)=\eta(t/R).
\]

Direct calculation gives
\begin{multline}
|u(X)-u(Y)|^2=|\chi_R(t)u(X)-\chi_R(\tau)u(Y)|^2+|\eta_R(t)u(X)-\eta_R(\tau)u(Y)|^2
\\
-u(X)u(Y)\left(|\chi_R(t)-\chi_R(\tau)|^2+
|\eta_R(t)-\eta_R(\tau)|^2\right).    
\end{multline}

Since 
\[
|\chi_R(t)-\chi_R(\tau)|^2+
|\eta_R(t)-\eta_R(\tau)|^2\leqslant
C\min\left\{1,\frac{|t-\tau|^2}{R^2}\right\},
\]
%
we obtain
\begin{align*}
Q_{s,\Omega_+}^{\rm Mix}[u]&\geqslant Q_{s,\Omega_+}^{\rm Mix}[\chi_Ru]+Q_{s,\Omega_+}^{\rm Mix}[\eta_Ru]\nonumber\\&\quad -
C\iint\limits_{\R^{n+1}_+\times\R^{n+1}_+}
\frac{|u(X)|^2+|u(Y)|^2}{|X-Y|^{n+1+2s}}\,\min\left\{1,\frac{|t-\tau|^2}{R^2}\right\}\,dX\,dY.
\end{align*}
By symmetry, the last double integral is equal to
\[
2\int\limits_{\R^{n+1}_+}|u(X)|^2\bigg(\,\int\limits_{\R^{n+1}_+}
\frac{\min\left\{1,\frac{|t-\tau|^2}{R^2}\right\}}{|X-Y|^{n+1+2s}}\,dY\bigg)dX.
\]
Similarly to \eqref{killing}, the inner integral here can be estimated as
\begin{multline*}
C\int\limits_0^\infty\min\left\{1,\frac{|t-\tau|^2}{R^2}
\right\}|t-\tau|^{-1-2s}\,d\tau
\leqslant C\int\limits_0^\infty
\min\left\{1,\frac{\tau^2}{R^2}\right\}\tau^{-1-2s}\,d\tau
\\
=C\bigg(
R^{-2}\int\limits_0^R \tau^{1-2s}\,d\tau +\int\limits_R^\infty \tau^{-1-2s}\,d\tau
\bigg)= CR^{-2s}.
\end{multline*}
Consequently,
\[
Q_{s,\Omega_+}^{\rm Mix}[u]\geqslant Q_{s,\Omega_+}^{\rm Mix}[\chi_Ru]
+Q_{s,\Omega_+}^{\rm Mix}[\eta_Ru]-CR^{-2s}\|u\|_{L^2(\Omega_+)}^2.
\]

Now we notice that 
$\chi_Ru\in \widetilde H^s(\Omega_+)$ for any $u\in\widehat H^s(\Omega_+)$.
By \cite[Theorem 1]{BN}, we have
\[
Q_{s,\Omega_+}^{\rm R}[\chi_Ru]
\geqslant
\Lambda_s(\omega)
\|\chi_Ru\|_{L^2(\Omega_+)}^2.
\]
Thus, relations \eqref{killing1} and \eqref{killing} give
\[
Q_{s,\Omega_+}^{\rm Mix}[\chi_Ru]=Q_{s,\Omega_+}^{\rm R}[\chi_Ru]-
K_s\int\limits_{\Omega_+}t^{-2s}|\chi_Ru|^2\,dX\geqslant
\bigl(\Lambda_s(\omega)-K_sR^{-2s}\bigr)\|\chi_Ru\|_{L^2(\Omega_+)}^2,
\]
and
\[
Q_{s,\Omega_+}^{\rm Mix}[u]\geqslant\bigl(\Lambda_s(\omega)-K_sR^{-2s}\bigr)\|\chi_Ru\|_{L^2(\Omega_+)}^2-CR^{-2s}\|u\|_{L^2(\Omega_+)}^2.
\]
Since $\chi_R(t)\equiv1$ for $t\geqslant2R$, we have
\[
\|\chi_Ru\|_{L^2(\Omega_+)}^2\geqslant\|u\|_{L^2(\Omega_+)}^2-
\|u\|_{L^2(\omega\times(0,2R))}^2,
\]
and \eqref{eq:lower-bound} follows.
\end{proof}

\begin{proof}[Proof of Theorem \ref{thm:main1}]
First, we claim that 
$[\Lambda_s(\omega), +\infty)\subset 
\sigma_{ess}((-\Delta^{D,N}_{\Omega_+})^s_{\rm Mix})$. To prove this, we take any number $\Lambda\geqslant \Lambda_s(\omega)$ and construct a Weyl sequence that is a sequence $\{u_m\}_{m=1}^{+\infty}$ in the domain of $(-\Delta^{D,N}_{\Omega_+})^s_{\rm Mix}$ such that 
$$\|u_m\|_{L^2(\Omega_+)}=1, \quad
u_m\stackrel{L^2\ }{\rightharpoonup} 0 \quad\mbox{and}\quad \|(-\Delta^{D,N}_{\Omega_+})^s_{\rm Mix}u_m-\Lambda u_m\|_{L^2(\Omega_+)}\to 0 \quad\mbox{as}\quad m\to\infty.
$$
We use the sequence $\{v_m\}_{m=1}^{+\infty}$, constructed in \cite[Theorem 1]{BN} for
the restricted FL in the cylinder 
$\Omega$. These functions are orthogonal in $L^2$, belong to the domain of $(-\Delta_{\Omega})^s_{\rm R}$, and ${\rm supp}(v_m)\subset \{t\geqslant R_m\}$ with $R_m\to\infty$ as $m\to\infty$. Therefore, they belong to the domains of both $(-\Delta^{D,N}_{\Omega_+})^s_{\rm Mix}$, and moreover,
\begin{multline*}
(-\Delta^D_{\Omega_+})^s_{\rm Mix}v_m(X)= (-\Delta^N_{\Omega_+})^s_{\rm Mix}v_m(X)
\\
= 2c_{n+1,s}\, V.P. \int\limits_{\mathbb R^{n+1}_+}\frac{v_m(X)-v_m(Y)}{|X-Y|^{n+1+2s}}\, dY 
=(-\Delta_{\Omega})^s_{\rm R}v_m(X)-  v_m(X) M(X).
\end{multline*}
It is shown in \cite[Theorem 1]{BN} that
$$
\frac{\|(-\Delta_{\Omega})^s_{\rm R}v_m-\Lambda v_m\|_{L^2(\Omega_+)}}{\|v_m\|_{L^2(\Omega_+)}}\to 0 \quad\mbox{as}\quad m\to\infty,
$$
whereas by \eqref{killing} we have 
$$
\frac{\|(-\Delta^{D,N}_{\Omega_+})^s_{\rm Mix}v_m-(-\Delta_{\Omega})^s_{\rm R}v_m\|_{L^2(\Omega_+)}}{\|v_m\|_{L^2(\Omega_+)}}\leqslant K_sR_m^{-2s}\to 0 \quad\mbox{as}\quad m\to\infty.
$$
Thus, $\{v_m/\|v_m\|_{L^2(\Omega_+)}\}_{m=1}^{+\infty}$ is a Weyl sequence for both mixed FLs in $\Omega_+$ at the level 
$\Lambda$, and the claim follows.
\medskip

To prove the opposite inclusion, we argue by contradiction. Consider $\lambda= \Lambda_s(\omega)-2\delta$ with some positive $\delta$ and assume that 
$\lambda\in\sigma_{ess}((-\Delta^D_{\Omega_+})^s_{\rm Mix})$ or $\lambda\in\sigma_{ess}((-\Delta^N_{\Omega_+})^s_{\rm Mix})$. Then corresponding Weyl sequence $\{u_m\}_{m=1}^{+\infty}$ satisfies
\begin{equation}
\label{Th3-Weil}
Q_{s,\Omega_+}^{\rm Mix}[u_m]\to \lambda \quad \mbox{as} \quad m\to+\infty.  
\end{equation}
However, choosing $R$ so large that $CR^{-2s}\le\delta$, we obtain by Lemma~\ref{lm:eps} 
$$
Q_{s,\Omega_+}^{\rm Mix}[u_m]\geqslant (\Lambda_s(\omega) -CR^{-2s}) - C\|u_m\|^2_{L^2(\omega\times(0,2R))}\geqslant \lambda+\delta - C\|u_m\|^2_{L^2(\omega\times(0,2R))}.
$$
By \eqref{Th3-Weil}, the sequence 
$\{u_m\}$ is bounded in $H^s(\omega\times(0,2R))$. By the Rellich Theorem, it is precompact in $L^2(\omega\times(0,2R))$. Since $u_m\rightharpoonup 0$ in $L^2(\Omega_+)$, we obtain
$$
\|u_m\|_{L^2(\omega\times(0,2R))}\to 0\quad\Longrightarrow\quad \liminf Q_{s,\Omega_+}^{\rm Mix}[u_m]\geqslant\lambda+\delta,
$$
that contradicts \eqref{Th3-Weil}.
\end{proof}

\section{Proof of Theorem \ref{thm:main2}}

Since $\widetilde H^s(\Omega_+)\subset\widehat H^s(\Omega_+)$, we have
$$
\inf \sigma((-\Delta^N_{\Omega_+})^s_{\rm Mix})\leqslant\inf\sigma((-\Delta^D_{\Omega_+})^s_{\rm Mix}),
$$
so, in view of Theorem \ref{thm:main1}, to ensure the existence of discrete spectrum it suffices to prove
$$
\inf \sigma((-\Delta^D_{\Omega_+})^s_{\rm Mix})< \Lambda_s(\omega).
$$
This can be done via the max-min principle (see, e.g., \cite[\S 10.2]{BS}) by construction of a function $u\in \widetilde{H}^s(\Omega_+)$ that satisfies the inequality
$$
Q_{s,\Omega_+}^{\rm Mix}[u]-\Lambda_s(\omega) \|u\|_{L^2(\Omega_+)}^2<0.
$$

Let $\Phi_s$ be the normalized eigenfunction of the operator $(-\Delta_{\omega})^s_{\rm R}$ on the cross-section $\omega$, corresponding to the eigenvalue 
$\Lambda_s(\omega)$. We put $u_m(X)=\frac 1m \Phi_s(x)\chi(t/m^2)$, where $\chi(t)$ is a smooth cutoff function such that
$$
{\rm supp}(\chi)=[1,2], \qquad \|\chi\|_{L^2}=1.
$$
Then $u_m\in \widetilde{H}^s(\Omega_+)$ and 
$\|u_m\|_{L^2(\Omega_+)}=1$, whereas formulae \eqref{killing1} and \eqref{killing} give
\begin{equation}
\label{QM}
Q_{s,\Omega_+}^{\rm Mix}[u_m]\leqslant Q_{s,\Omega_+}^{\rm R}[u_m]-K_s (2m^2)^{-2s}.
\end{equation}
Further, 
\begin{multline}
\label{QR}
Q_{s,\Omega_+}^{\rm R}[u_m] =\int\limits_{\mathbb R^{n+1}}(|\xi|^{2}+\zeta^2)^s|{\cal F}\!_{n+1}u_m(\xi,\zeta)|^2\, d\xi d\zeta \\
=\iint\limits_{\mathbb R^n\times\mathbb R}(|\xi|^{2}+\zeta^2)^s|{\cal F}\!_n \Phi_s(\xi)|^2\, d\xi\, |m{\cal F}\!_1 \chi(m^2\zeta)|^2\, d\zeta\\
=\iint\limits_{\mathbb R\times\mathbb R^n}(|\xi|^{2}+(\zeta/m^2)^2)^s|{\cal F}\!_n \Phi_s(\xi)|^2\, d\xi\, |{\cal F}\!_1 \chi(\zeta)|^2\, d\zeta,
\end{multline}
and
\begin{equation}
\label{Lambda}
\Lambda_s(\omega)=Q_{s,\omega}^{\rm R}[\Phi_s]=\int\limits_{\mathbb R^n}|\xi|^{2s}|{\cal F}\!_n \Phi_s(\xi)|^2\, d\xi\\
=\iint\limits_{\mathbb R\times\mathbb R^n}
|\xi|^{2s}|{\cal F}\!_n \Phi_s(\xi)|^2\, d\xi\, |{\cal F}\!_1 \chi(\zeta)|^2\, d\zeta.    
\end{equation}
By concavity of the function $r\mapsto r^s$ we obtain for $a,b\geqslant0$
$$
\begin{cases}
(a+b)^s-a^s\leqslant b^s\\
(a+b)^s-a^s\leqslant s\, a^{s-1}b
\end{cases}
\quad \Longrightarrow\quad
(a+b)^s-a^s\leqslant \sqrt{s}\, a^{\frac{s-1}{2}}b^{\frac{s+1}{2}},
$$
so \eqref{QR} and \eqref{Lambda} imply
$$
Q_{s,\Omega_+}^{\rm R}[u_m] - \Lambda_s(\omega)\|u_m\|_{L^2(\Omega_+)}^2 \leqslant \int\limits_{\mathbb R^n}
|\xi|^{s-1}|{\cal F}\!_n \Phi_s(\xi)|^2\, d\xi
\int\limits_{\mathbb R} \frac {|\zeta|^{s+1}}{m^{2(s+1)}}\, |{\cal F}\!_1 \chi(\zeta)|^2\, d\zeta.
$$
Since $\Phi_s$ and $\chi$ are compactly supported and $\chi$ is smooth, the latter integrals converge and \eqref{QM} gives for large $m$
$$
Q_{s,\Omega_+}^{\rm Mix}[u_m]-\Lambda_s(\omega) \|u_m\|_{L^2(\Omega_+)}^2 \leqslant Cm^{-2(s+1)}-2^{-2s}K_sm^{-4s}<0,
$$
which completes the proof.

The last statement of the theorem is quite standard. Clearly $Q_{s,\Omega_+}^{\rm Mix}[|u|]<Q_{s,\Omega_+}^{\rm Mix}[u]$ for any sign-changing function $u\in\widehat H^s(\Omega_+)$. Since the principal eigenfunction minimizes the Rayleigh quotient, we can assume that it is non-negative in $\Omega_+$. By the strong maximum principle, see, e.g., \cite{MN19}, it is positive in $\Omega_+$. Finally, the principal eigenvalue is simple because otherwise the corresponding eigenspace contains a sign-changing function. \hfill$\square$

\section{Proof of Theorem \ref{thm:main3}}

Since $\widetilde H^s(\Omega_+)\subset\widehat H^s(\Omega_+)$,
we easily have
\begin{equation}
\label{leq}
\lambda_{1,s}^{MN}(\Omega_+)
\leqslant \lambda_{1,s}^{MD}(\Omega_+).    
\end{equation}
We proceed by contradiction. Let $s\in (1/2,1)$. Suppose that equality holds in \eqref{leq}, and denote the common value by $\lambda$ for brevity.
By Theorem~\ref{thm:main2}, we can choose a positive eigenfunction
${\bf u}\in\widetilde H^s(\Omega_+)$ corresponding to
$\lambda_{1,s}^{MD}(\Omega_+)$, with $\|{\bf u}\|_{L^2(\Omega_+)}=1$.
Then ${\bf u}$ also minimizes the Rayleigh quotient on
$\widehat H^s(\Omega_+)$ and hence is an eigenfunction of
$(-\Delta^N_{\Omega_+})^s_{\rm Mix}$ in the weak sense, e.g. for any $\varphi\in\widehat H^s(\Omega_+)$ we have
\begin{equation}\label{eq:main3-weak}
Q_{s,\Omega_+}^{\rm Mix}[{\bf u},\varphi]:= c_{n+1,s}
\iint\limits_{\mathbb R^{n+1}_+\times\mathbb R^{n+1}_+} 
\frac{({\bf u}(X)-{\bf u}(Y))(\varphi(X)-\varphi(Y))}{|X-Y|^{n+1+2s}}\, dX\,dY
=\lambda\int\limits_{\Omega_+}{\bf u}\varphi\,dX.
\end{equation}

First we prove a simple auxiliary assertion.

\begin{lemma}\label{ab}
Let $a,b, k\geqslant0$, $\beta\geqslant1$. Then
\begin{multline}\label{Cheb}
\bigl(a\min\{a,k\}^{\beta-1}
      -b\min\{b,k\}^{\beta-1}\bigr)^2\\
\leqslant
\frac{\beta^2}{2\beta-1}(a-b)
\bigl(a\min\{a,k\}^{2\beta-2}
      -b\min\{b,k\}^{2\beta-2}\bigr).
\end{multline}
\end{lemma}

\begin{proof}
Consider the function
$$
f(s)=\begin{cases}
    \beta s^{\beta-1}, & s\leqslant k;\\
    k^{\beta-1}, & s> k.
\end{cases}
$$
By the Cauchy--Bunyakovsky inequality, we have
$$
\Big(\int\limits_b^af(s)\,ds\Big)^2\leqslant (a-b) \int\limits_b^a f^2(s)\,ds.
$$
The left-hand side here equals the left-hand side in \eqref{Cheb}, while the right-hand side is not greater than the right-hand side in \eqref{Cheb} due to $\frac{\beta^2}{2\beta-1}\geqslant1$.
\end{proof}

Now we establish the boundedness of ${\bf u}$. To this end, we adapt
the Moser iteration used in the proof of \cite[Lemma 3.1]{AFR}
to our mixed quadratic form.

Let $p\geqslant2$, and suppose that ${\bf u}\in L^p(\Omega_+)$.
For $k>0$, put
\[
    {\bf u}_k=\min\{{\bf u},k\},\qquad
    \varphi={\bf u}\,{\bf u}_k^{p-2},\qquad
    v_k={\bf u}\,{\bf u}_k^{\frac p2-1}.
\]
It is easy to check that $\varphi$ and $v_k$ belong to $\widehat H^s(\Omega_+)$ (and $\varphi, v_k\in \widetilde H^s(\Omega_+)$ if ${\bf u}\in \widetilde H^s(\Omega_+)$).

Consequently, using \eqref{eq:main3-weak} with the test function $\varphi$,
we apply \eqref{Cheb} with $\beta=\frac p2$ and obtain
\[
Q_{s,\Omega_+}^{\rm Mix}[v_k]
\leqslant 
\frac {p^2}{4(p-1)} Q_{s,\Omega_+}^{\rm Mix}[{\bf u},\varphi]
=\frac {p^2\lambda}{4(p-1)}\int\limits_{\Omega_+}{\bf u}^2{\bf u}_k^{p-2}\,dX\leqslant \frac{p\lambda}2\,\|{\bf u}\|_{L^p(\Omega_+)}^p.
\]
Since the mixed quadratic form gives the square of an equivalent norm in $\widehat H^s(\Omega_+)$, the embedding theorem gives
\[
\|v_k\|_{L^{2_s^*}(\Omega_+)}^2
\leqslant
C Q_{s,\Omega_+}^{\rm Mix}[v_k] \leqslant 
\frac {C\lambda p}2\,\|{\bf u}\|_{L^p(\Omega_+)}^p
\]
(here we denote by $2_s^*=\frac{2(n+1)}{n+1-2s}$ the critical Sobolev exponent).

Letting $k\to+\infty$, we conclude that
\begin{equation}\label{eq:mixed-moser}
    \|{\bf u}\|_{L^{\frac{2_s^*}2 p}(\Omega_+)}
    \leqslant
    (\tfrac{C\lambda p}2)^{\frac 1p}
    \|{\bf u}\|_{L^p(\Omega_+)},
    \qquad p\geqslant2,
\end{equation}
provided that ${\bf u}\in L^p(\Omega_+)$.

Starting with $p_0=2$ and setting $p_j=2(2_s^*/2)^j$,
we iterate \eqref{eq:mixed-moser} and obtain
\begin{equation*}
    \|{\bf u}\|_{L^{p_m}(\Omega_+)}
    \leqslant \prod\limits_{j=0}^{m-1}
    (\tfrac{C\lambda p_j}2)^{\frac 1{p_j}}
    \|{\bf u}\|_{L^2(\Omega_+)}.
\end{equation*}
We push $m\to\infty$, the infinite product converges and we conclude that ${\bf u}\in L^p(\Omega_+)$ for any $p\in[2,+\infty]$.
By \cite[Corollary 5.4]{F}, ${\bf u}\in \mathcal {C}^{\alpha}$ for some $\alpha \in (0,1)$ up to the base $\omega\times\{0\}$. Since $s>1/2$ and the zero extension of ${\bf u}$ belongs to
$H^s(\R^{n+1})$, its trace on $\{t=0\}$ is zero.

Let $x_0\in\omega$ and $X_0=(x_0;0)$. We choose $r>0$ such that
$\overline{B^n_{4r}(x_0)}\subset\omega$ and take the cutoff function 
$\zeta\in{\cal C}^\infty_0(B^{n+1}_{4r}(X_0))$ such that
$0\leqslant\zeta\leqslant1$ and $\zeta=1$ in $B^{n+1}_{2r}(X_0)$.
Then $\zeta \mathbf{u} \in H^s(\R^{n+1}_+)\cap \mathcal C(\overline{\R^{n+1}_+})$, and
for $\varphi$ supported in $B^{n+1}_r(X_0)\cap\R^{n+1}_+$ the relation \eqref{eq:main3-weak}
can be rewritten as follows:
\[
Q_{s,\Omega_+}^{\rm Mix}[{\zeta\bf u},\varphi]=\int\limits_{(B^{n+1}_r)_+} g(X)\varphi(X)\,dX,
\]
where
\[
g(X)=\lambda \mathbf{u} (X)+2c_{n+1,s}
\int\limits_{\R^{n+1}_+}
\frac{(1-\zeta(Y))\mathbf u(Y)}{|X-Y|^{n+1+2s}}\,dY.
\]
The latter term is evidently bounded,
as its integration set is separated from $X$. 
Thus, if we extend $g$ by zero outside the half-ball, Corollary 5.7 in \cite{F} applies. Since $\zeta{\bf u}={\bf u}$ in the half-ball, this gives
\begin{equation}\label{eq:main3-normal}
{\bf u}(x_0;\cdot)\in{\mathcal C}^1[0,r/2],\qquad \partial_t{\bf u}(X_0)=0.
\end{equation}

On the other hand, from \eqref{eq:main3-weak} we obtain
for every nonnegative $\varphi\in\widetilde H^s(\Omega_+)$
\[
Q_{s,\Omega_+}^{\rm R}[\mathbf u,\varphi]:=
c_{n+1,s}
\iint\limits_{\mathbb R^{n+1}\times\mathbb R^{n+1}} 
\frac{({\bf u}(X)-{\bf u}(Y))(\varphi(X)-\varphi(Y))}{|X-Y|^{n+1+2s}}\, dX\,dY\geqslant
Q_{s,\Omega_+}^{\mathrm{Mix}}[\mathbf u,\varphi]
\geq0.
\]
So, ${\bf u}$ is a weak supersolution of the equation 
$(-\Delta_{\Omega_+})^s_{\rm R}u=0$.

Now we consider ${\bf u}$ as a weak supersolution of
\[
(-\Delta_B)^s_{\rm R}u=0,
\]
where $B=B_r^{n+1}((x_0;r))\subset\Omega_+$ is a ball
tangent to the base at $X_0$. Since $\mathbf u\geq0$ in $\R^{n+1}\setminus B$, by \cite[Lemma~2.7]{IMS} there exists
$c>0$ such that
\[
\mathbf u(X)\geqslant c\,\operatorname{dist}(X,\partial B)^s,\qquad X\in B.
\]
In particular,
\[
\frac{\mathbf u(x_0;t)}{t}\geqslant ct^{s-1}\to+\infty\qquad\text{as }t\searrow0,
\]
that contradicts \eqref{eq:main3-normal}.\hfill$\square$

\section{Proof of Theorem \ref{thm:main4}}

We prove the statement for the Dirichlet mixed FL, for the Neumann case the proof is the same.
We begin with the sum of two balls $\omega'=\omega^1\cup \omega^2$, where $\omega^1=B_1^n(0)$, $\omega^2=B_1^n(R\cdot{\bf e}_1)$, and ${\bf e}_1$ is the first basis vector. Denote corresponding semicylinders by $\Omega'_+=\omega'\times\mathbb R_+$ and 
$\Omega^{1,2}_+=\omega^{1,2}\times\mathbb R_+$.

Let $U(x)=u_1(x)+u_2(x)$, where $u_1\in \widetilde H^s(\omega^1)$ and $u_2\in \widetilde H^s(\omega^2)$. 
It is easy to see that for $R$ large enough
\begin{multline*}
Q_{s,\omega'}^{\rm R}[U]=Q_{s,\omega^1}^{\rm R}[u_1]+Q_{s,\omega^2}^{\rm R}[u_2]-c_{n,s}
\iint\limits_{\omega^1\times\omega^2} 
\frac{4u_1(x)u_2(y)}{|x-y|^{n+2s}}\, dx\,dy
\\
\geqslant \Lambda_s(\omega^1)\big(\|u_1\|_{L^2(\omega^1)}^2+\|u_2\|_{L^2(\omega^2)}^2\big)-CR^{-(n+2s)}\|u_1\|_{L^2(\omega^1)}\|u_2\|_{L^2(\omega^2)},
\end{multline*}
and therefore,
$$
\Lambda_s(\omega')\geqslant \Lambda_s(\omega^1)-CR^{-(n+2s)}.
$$
Hence, Theorems~\ref{thm:main2} and~\ref{thm:main1} show that for $R$ large enough 
\begin{equation}\label{eq:lambda}
\lambda_{1,s}^{MD}(\Omega^1_+)<\Lambda_s(\omega')=\inf \sigma_{ess}((-\Delta^D_{\Omega'_+})^s_{\rm Mix}).    
\end{equation}

Now denote by ${\bf u}_1$ the principal eigenfunction of $(-\Delta^D_{\Omega^1_+})^s_{\rm Mix}$ normalized in $L^2(\Omega^1_+)$, and set ${\bf u}_2(x;t)={\bf u}_1(x-R\cdot{\bf e}_1;t)$. Let ${\bf U}=\gamma_1{\bf u}_1+\gamma_2{\bf u}_2$. It is easy to see that for $R$ large enough
\begin{multline*}
Q_{s,\Omega'_+}^{\rm Mix}[{\bf U}]=\gamma_1^2Q_{s,\Omega^1_+}^{\rm Mix}[{\bf u}_1]+\gamma_2^2Q_{s,\Omega^2_+}^{\rm Mix}[{\bf u}_2]-\gamma_1\gamma_2c_{n+1,s}
\iint\limits_{\Omega^1_+\times\Omega^2_+} 
\frac{4{\bf u}_1(X){\bf u}_2(Y)}{|X-Y|^{n+1+2s}}\, dX\,dY
\\
\leqslant \lambda_{1,s}^{MD}(\Omega^1_+)\big(\gamma_1^2+\gamma_2^2\big)+CR^{-(n+2s)}|\gamma_1\gamma_2|\leqslant
\big(\lambda_{1,s}^{MD}(\Omega^1_+)+CR^{-(n+2s)}\big)\|{\bf U}\|^2_{L^2(\Omega'_+)},
\end{multline*}
so, taking into account \eqref{eq:lambda}, we conclude that the value of the corresponding Rayleigh quotient on the space ${\rm Span}({\bf u}_1,{\bf u}_2)$ is strictly less than $\inf \sigma_{ess}((-\Delta^D_{\Omega'_+})^s_{\rm Mix})$. 

Notice that $\omega'$ and $\Omega'_+$ are not connected. We define $\omega$ as two balls $\omega^1$ and $\omega^2$ connected with a thin channel, and set $\Omega_+=\omega\times\mathbb R_+$. Then the quadratic form $Q_{s,\omega}^{\rm R}$ is a small perturbation of $Q_{s,\omega'}^{\rm R}$, so $\Lambda_s(\omega)\to\Lambda_s(\omega')$ as the width of the channel tends to zero. Therefore, for sufficiently thin channel the value of the corresponding Rayleigh quotient in space ${\rm Span}({\bf u}_1,{\bf u}_2)$ is strictly less than $\inf \sigma_{ess}((-\Delta^D_{\Omega_+})^s_{\rm Mix})$. 
By the max-min principle, the spectrum of the Dirichlet mixed FL in 
$\Omega_+$ contains at least two eigenvalues. The construction of the domain providing at least $N$ eigenvalues is similar.\hfill$\square$

\medskip

{\bf Conjecture}. If $\omega$ is a convex domain, then the eigenvalue of $((-\Delta^{D,N}_{\Omega_+})^s_{\rm Mix})$ is unique. In particular, it is unique if $\omega\subset\mathbb R$ is an interval.

\end{document}